\documentclass[reqno]{amsart}
\usepackage{amssymb}
\usepackage{graphicx}
\usepackage[expansion=false]{microtype}
\usepackage{float}
\usepackage{pgfplots}
\usepgfplotslibrary{groupplots}
\pgfplotsset{compat=1.18}
\usepackage[numbers,sort&compress]{natbib}
\usepackage[
    colorlinks=true,
    citecolor=blue,
    linkcolor=blue,
    urlcolor=blue
]{hyperref}

\hypersetup{
  pdftitle={Some Relations between Intermediate Dimensions and Intermediate Topological Entropies},
  pdfauthor={Yujun Ju and Yu Liu}
}

\theoremstyle{plain}
\newtheorem{theorem}{Theorem}[section]

\newtheorem{proposition}[theorem]{Proposition}
\newtheorem{corollary}[theorem]{Corollary}
\theoremstyle{definition}
\newtheorem{definition}[theorem]{Definition}
\theoremstyle{remark}
\newtheorem{remark}[theorem]{Remark}
\newtheorem{example}[theorem]{Example}
\numberwithin{equation}{section}
\newcommand{\ldim}{\mathop{\underline{\dim}}\nolimits}
\newcommand{\udim}{\mathop{\overline{\dim}}\nolimits}
\newcommand{\lh}{\underline h}
\newcommand{\uh}{\overline h}
\newcommand{\lch}{\underline{Ch}}
\newcommand{\uch}{\overline{Ch}}
\newcommand{\diam}{\operatorname{diam}}
\newcommand{\NN}{\mathbb N}
\newcommand{\TT}{\mathbb T}
\newcommand{\RR}{\mathbb R}
\begin{document}
\interdisplaylinepenalty=10000

\title[Intermediate entropy and dimension]{Some Relations between Intermediate Dimensions and Intermediate Topological Entropies}
\author{Yujun Ju}
\address{School of Mathematics and Statistics,\newline
  Chongqing Technology and Business University,\newline
  Chongqing 400067, People's Republic of China}
\email{\href{mailto:yjju@ctbu.edu.cn}{yjju@ctbu.edu.cn}}

\author{Yu Liu}
\address{School of Mathematics, Northwest University,\newline
  Xi'an 710127, People's Republic of China}
\email{\href{mailto:liuyu_yzr@126.com}{liuyu\_yzr@126.com}}

\thanks{Corresponding author: Yujun Ju}

\begin{abstract}
This paper investigates the relations between intermediate dimensions
and intermediate topological entropies for dynamical systems generated
by Lipschitz or locally expanding maps on compact metric spaces.
Based on these relations, we use known examples of intermediate
dimensions from Falconer et al. (Math Z 296:813--830, 2020)
to obtain nontrivial examples of intermediate topological entropy.
Furthermore, we establish continuity inequalities for intermediate
topological entropies, analogous to the corresponding inequality
for intermediate dimensions, showing that for \(0<\theta<\phi\le 1\),
\[
\begin{aligned}
\lh_\phi(f,Z)
&\le \frac{\theta}{\phi}\lh_\theta(f,Z)
+\left(1-\frac{\theta}{\phi}\right)h_{\mathrm{top}}(f),\\
\uh_\phi(f,Z)
&\le \frac{\theta}{\phi}\uh_\theta(f,Z)
+\left(1-\frac{\theta}{\phi}\right)h_{\mathrm{top}}(f),
\end{aligned}
\]
where \(h_{\mathrm{top}}(f)\) denotes the classical topological entropy of \(f\) on \(X\).
\end{abstract}
\maketitle
\enlargethispage{2pt}

\section{Introduction}\label{sec:introduction}

The Hausdorff and box dimensions are two widely studied notions of
dimension in fractal geometry. For many natural sets these dimensions
differ, indicating some inhomogeneity in their geometric structure.
Falconer, Fraser and Kempton \cite{FFK2020} introduced a family of dimensions, called the intermediate dimensions, which depend on a parameter $\theta \in [0,1]$, by insisting that the sizes of the covering
sets lie in intervals of the form $[\delta^{1/\theta},\delta]$. Hausdorff and box dimensions are the two extreme cases $\theta = 0$ and $1$, respectively. For every set, the intermediate dimensions are continuous with respect to
$\theta$ on $(0,1]$, but may be discontinuous at $\theta=0$.
Explicit formulas have been obtained for Bedford--McMullen carpets
\cite{BanajiKolossvary2024} and
infinitely generated self-conformal sets \cite{BanajiFraser2023}. Further developments can be found in \cite{BFF2021,BanajiRutar2022,Banaji2023,Feng2024,
AngeliniMolter2025,FraserTyson2026,AngeliniMolter2026}
and the references therein.

Motivated by intermediate dimensions, intermediate topological
entropies have recently been introduced as their dynamical analogues.
Liu, Selmi and Li \cite{LiuSelmiLi2026} introduced lower and upper
$\theta$-intermediate topological entropies for autonomous dynamical
systems, where $\theta\in[0,1]$. For $0\le \theta\le 1$, the lengths $n$
of strings in admissible covers are required to satisfy
$N\le n\le N^{1/\theta}$. They established a dynamical Frostman
lemma, a mass distribution principle and an upper product formula.
Ju \cite{Ju2026} introduced a different interpolation for subsets
of nonautonomous dynamical systems by imposing the restriction
\(
N\le n<N/\theta+1.
\) 
The resulting intermediate entropies satisfy
inequalities analogous to those for intermediate dimensions \cite[Proposition~14.2]{FalconerSurvey2021},
which imply that they are
continuous with respect to $\theta$ on $(0,1]$, but may be
discontinuous at $\theta=0$.
Both constructions are based on the Carath\'eodory--Pesin structure \cite{Pesin1997}, with Bowen topological entropy and the lower
and upper capacity topological entropies as the two extreme cases
$\theta=0$ and $1$, respectively.

Relations between topological entropy and dimension have been
extensively studied. Dai, Zhou and Geng \cite{DaiZhouGeng1998}
established an upper bound for the topological entropy of Lipschitz
maps in terms of Hausdorff dimension. Misiurewicz
\cite{Misiurewicz2004} provided a direct proof of this conclusion by using the Bowen topological entropy, while Fang et al.
\cite{Fang2012} obtained a reverse inequality for locally
expanding maps. 
Ju and Yang \cite{JuYang2021} extended the corresponding
inequalities relating entropy and dimension to capacity
topological entropies and box dimensions for nonautonomous
dynamical systems.
Further related results can be found in \cite{Dai2005,MaWu2010,ZhaoPesin2015,RothRoth2020,Wang2022}.

In this paper, we establish relations between intermediate dimensions
and intermediate topological entropies for autonomous dynamical
systems by adopting the interpolation introduced in \cite{Ju2026}.
Write $\ldim_\theta Z$ and $\udim_\theta Z$ for the lower and upper
intermediate dimensions of $Z$, and $\lh_\theta(f,Z)$ and
$\uh_\theta(f,Z)$ for the corresponding intermediate topological
entropies. Our main results are as follows.

\begin{samepage}
\begin{theorem}\label{thm:lipschitz}
Let $(X,d)$ be a compact metric space and let
$f:X\to X$ be Lipschitz continuous with a Lipschitz constant $L>1$.
Then for every $Z\subseteq X$ and $\theta\in[0,1]$,
\[
\lh_\theta(f,Z)\le (\log L)\ldim_\theta Z,
\qquad
\uh_\theta(f,Z)\le (\log L)\udim_\theta Z.
\]
\end{theorem}
\end{samepage}

\begin{theorem}\label{thm:expansion}
Let $(X,d)$ be a compact metric space and let
$f:X\to X$ be continuous and locally $\lambda$-expanding for some $\lambda>1$.
Then for every $Z\subseteq X$ and $\theta\in[0,1]$,
\[
(\log\lambda)\ldim_\theta Z\le \lh_\theta(f,Z),
\qquad
(\log\lambda)\udim_\theta Z\le \uh_\theta(f,Z).
\]
\end{theorem}

When $f$ is Lipschitz continuous and locally expanding with
the same constant $L>1$, these inequalities yield an exact relation between intermediate topological entropies and intermediate dimensions. This allows us to obtain nontrivial intermediate entropy spectra for doubling maps using the examples in \cite{FFK2020}.  In particular, these examples show that intermediate topological
entropies can distinguish subsets with the same Bowen and
capacity topological entropies (see Remark~\ref{rem:distinction}).

We also establish the following continuity inequalities for intermediate
topological entropies, analogous to those for intermediate dimensions
in \cite{FFK2020}.
\begin{theorem}\label{thm:entropy-continuity}
Let $(X,d)$ be a compact metric space and let
$f:X\to X$ be continuous. Then for every
$Z\subseteq X$ and $0<\theta<\phi\le1$,
\begin{equation}\label{eq:lower-entropy-continuity}
\lh_\phi(f,Z)
\le \frac{\theta}{\phi}\lh_\theta(f,Z)
+\left(1-\frac{\theta}{\phi}\right)
h_{\mathrm{top}}(f).
\end{equation}
\begin{equation}\label{eq:upper-entropy-continuity}
\uh_\phi(f,Z)
\le \frac{\theta}{\phi}\uh_\theta(f,Z)
+\left(1-\frac{\theta}{\phi}\right)
h_{\mathrm{top}}(f).
\end{equation}
\end{theorem}

The remainder of this paper is organized as follows.
Section~\ref{sec:preliminaries} recalls the necessary definitions and
preliminary results. Section~\ref{sec:comparison} establishes the main
entropy--dimension inequalities. Section~\ref{sec:examples} presents
examples. Section~\ref{sec:continuity} establishes continuity inequalities for intermediate topological entropies.

\section{Preliminaries}\label{sec:preliminaries}
Write $\NN=\{1,2,\ldots\}$ and $|U|=\diam U$. For a metric space $(X,d)$, let
\[
B(x,r)=\{y\in X:d(x,y)<r\}
\]
denote the open ball centered at $x$ with radius $r$.

\subsection{Intermediate Dimensions}

Intermediate dimensions were introduced by Falconer et al. \cite{FFK2020} for bounded subsets of Euclidean space to interpolate between
the Hausdorff and box dimensions, see \cite{FalconerSurvey2021} for a survey. 

\begin{definition}[{\cite{FFK2020}}]
Let $F\subseteq\mathbb{R}^n$ be a nonempty bounded set. For $0 \le \theta \le 1$ we define the lower $\theta$-intermediate dimension of $F$ by
\[
\begin{aligned}
\ldim_\theta F=\inf\Bigl\{& s\ge0:\
\text{for all }\varepsilon>0\text{ and all }\delta_0>0,
\text{ there exist }0<\delta\le\delta_0\\
&\text{and a cover }\{U_i\}\text{ of }F\text{ such that }
\delta^{1/\theta}\le|U_i|\le\delta\text{ and }
\sum_i|U_i|^s\le\varepsilon\Bigr\}.
\end{aligned}
\]
Similarly, we define the upper $\theta$-intermediate dimension of $F$ by
\[
\begin{aligned}
\udim_\theta F=\inf\Bigl\{& s\ge0:\ 
\text{for all }\varepsilon>0\text{ there exists }\delta_0>0
\text{ such that}\\
&\text{for all }0<\delta\le\delta_0,
\text{ there is a cover }\{U_i\}\text{ of }F\\
&\text{such that }\delta^{1/\theta}\le|U_i|\le\delta\text{ and }
\sum_i|U_i|^s\le\varepsilon\Bigr\}.
\end{aligned}
\]
\end{definition}
By convention, we set $\delta^{1/\theta}=0$ when $\theta=0$. It is immediate that
\[
\underline{\dim}_0 F = \overline{\dim}_0 F = \dim_{\mathrm{H}} F, \quad \underline{\dim}_1 F = \underline{\dim}_{\mathrm{B}} F \quad \text{and} \quad \overline{\dim}_1 F = \overline{\dim}_{\mathrm{B}} F,
\]
where $\dim_{\mathrm{H}} F$ denotes the Hausdorff dimension, 
and $\underline{\dim}_{\mathrm{B}} F$ and $\overline{\dim}_{\mathrm{B}} F$ 
represent the lower and upper box dimensions, respectively.
Furthermore, if $F\subseteq\mathbb{R}^n$ is bounded and $\theta\in[0,1]$, 
the $\theta$-intermediate dimensions satisfy the bounds between Hausdorff and box dimensions:
\[
0\le \dim_{\mathrm H}F\le \underline{\dim}_{\theta}F\le 
\overline{\dim}_{\theta}F\le\overline{\dim}_{\mathrm B}F\le n
~\text{and}~
0\le \underline{\dim}_{\theta}F\le \underline{\dim}_{\mathrm B}F\le n.
\]
As with box dimensions, when the lower and upper $\theta$-intermediate dimensions coincide we write simply 
$\dim_{\theta}F=\underline{\dim}_{\theta}F=\overline{\dim}_{\theta}F$ for the \(\theta\)-intermediate dimension of \(F\).

Banaji \cite{Banaji2023} subsequently generalized the
$\theta$-intermediate dimensions to $\Phi$-inter\-mediate
dimensions for nonempty totally bounded subsets of
uniformly perfect metric spaces with more than one point.
The problem in arbitrary metric spaces is that there may not exist sets
with the required constraints on diameter. Following Fraser and Tyson \cite[Sec.~3.3]{FraserTyson2026},
we modify the cost of a cover to define intermediate dimensions
for nonempty totally bounded subsets of arbitrary metric spaces.

Let $(X,d)$ be a metric space and $F\subseteq X$ a nonempty totally
bounded set. For $0 \le \theta\le1$, $s\ge0$ and $0<\delta<1$, define
\[
S^s_{\theta,\delta}(F)
=\inf\left\{\sum_i \max\left\{|U_i|,\delta^{1/\theta}\right\}^s:
F\subseteq\bigcup_iU_i,\quad
|U_i|\le\delta\right\},
\]
where the infimum is taken over all finite or
countable covers $\{U_i\}$ of $F$.

The lower and upper $\theta$-intermediate dimensions of $F$ are defined by
\begin{align}
\ldim_\theta F
&=\inf\left\{s\ge0:
\liminf_{\delta\to0}S^s_{\theta,\delta}(F)=0\right\},
\label{eq:lower-S}\\
\udim_\theta F
&=\inf\left\{s\ge0:
\limsup_{\delta\to0}S^s_{\theta,\delta}(F)=0\right\}.
\label{eq:upper-S}
\end{align}

At $\theta=0$, both dimensions coincide with the Hausdorff
dimension, while at $\theta=1$ they recover the lower and upper
box dimensions, respectively.
In particular,
$S^s_{1,\delta}(F)=\delta^s N_\delta(F)$, where $N_\delta(F)$
denotes the minimum number of sets of diameter at most $\delta$ needed to cover $F$.

For nonempty bounded subsets of $\mathbb{R}^n$, this formulation
agrees with the original definition of intermediate dimensions
introduced by Falconer et al.~\cite{FFK2020};
see also \cite[Sec.~3.3]{FraserTyson2026}.
Indeed, for $0<\theta<1$, every admissible cover for the original definition is also admissible for the modified one with the same cost.
Conversely, each covering set $U_i$ in the
modified definition can be enlarged to a set
$V_i\supseteq U_i$ satisfying
\(
|V_i|=\max\{|U_i|,\delta^{1/\theta}\}.
\)
Thus the two covering costs have the same
infimum at each scale $\delta$, yielding the
same lower and upper intermediate dimensions.

\subsection{Intermediate Topological Entropies}

Let $(X,d)$ be a compact metric space and $f:X\to X$ a continuous map.
For $n\in\NN$ and $x,y\in X$, define the Bowen metric on $X$ by
\[
d_n(x,y)=\max_{0\le j<n}d\left(f^jx,f^jy\right).
\]
For every $\varepsilon>0$, define the $(n,\varepsilon)$-Bowen ball centered at $x$ by
\[
B_n(x,\varepsilon)=\{y\in X:d_n(x,y)<\varepsilon\}.
\]

For any $Z\subseteq X$, a subset $F\subseteq X$ is called an
$(n,\varepsilon)$-spanning set of $Z$ if
\(
Z\subseteq\bigcup_{x\in F}B_n(x,\varepsilon).
\)
Let $r_n(Z,\varepsilon)$ denote the minimum cardinality
of an $(n,\varepsilon)$-spanning set of $Z$.
The classical topological entropy of $f$ \cite{Bowen1971,Dinaburg1970} is given by 
\[
h_{\mathrm{top}}(f)
=\lim_{\varepsilon\to0}
\limsup_{n\to\infty}
\frac{1}{n}\log r_n(X,\varepsilon).
\]

For $0\le \theta \le1$, $s\ge0$, $\varepsilon>0$ and $N\in\NN$,
put
\[
M_\theta(Z,s,\varepsilon,N)
=\inf\left\{\sum_i \exp(-sn_i)\right\},
\]
where the infimum is taken over finite or countable covers
$\{B_{n_i}(x_i,\varepsilon)\}_i$ of $Z$ with $x_i\in X$ and
$N\le n_i\le N/\theta$ with the convention that $N/0=+\infty$. 
Define
\[
\underline m_\theta(Z,s,\varepsilon)
=\liminf_{N\to\infty}M_\theta(Z,s,\varepsilon,N),
\]
\[
\overline m_\theta(Z,s,\varepsilon)
=\limsup_{N\to\infty}M_\theta(Z,s,\varepsilon,N).
\]
It is easy to show that there are critical values of $\underline m_\theta(Z,s,\varepsilon)$ and $\overline m_\theta(Z,s,\varepsilon)$ as
\begin{align*}
\lh_\theta(f,Z,\varepsilon)
&=\inf\{s\ge0:\underline m_\theta(Z,s,\varepsilon)=0\},\\
\uh_\theta(f,Z,\varepsilon)
&=\inf\{s\ge0:\overline m_\theta(Z,s,\varepsilon)=0\}.
\end{align*}
The lower and upper $\theta$-intermediate topological entropies are
\[
\lh_\theta(f,Z)=\lim_{\varepsilon\to0}\lh_\theta(f,Z,\varepsilon),
\qquad
\uh_\theta(f,Z)=\lim_{\varepsilon\to0}\uh_\theta(f,Z,\varepsilon).
\]
If
\(
\lh_\theta(f,Z)=\uh_\theta(f,Z),
\)
then the common value is called the \emph{$\theta$-intermediate topological entropy} of
$Z$ and is denoted by $h_\theta(f,Z)$.

The restriction $N\le n_i\le N/\theta$ yields the same lower
and upper intermediate topological entropies as the original
restriction $N\le n_i<N/\theta+1$ in \cite{Ju2026};
see \cite[Theorem~2.4]{JuPressure2026}.
Let $h^{B}(f,Z)$ denote Bowen topological entropy \cite{Bowen1973}, and let $\lch(f,Z)$ and $\uch(f,Z)$ denote
the lower and upper capacity topological entropies, respectively.
At the endpoints,
\[
\lh_0(f,Z)=\uh_0(f,Z)=h^{B}(f,Z),
\]
and
\[
\lh_1(f,Z)=\lch(f,Z),
\qquad
\uh_1(f,Z)=\uch(f,Z).
\]
In particular, when $Z=X$, we have
\[
\lch(f,X)=\uch(f,X)=h_{\mathrm{top}}(f).
\]

Furthermore, for every $Z\subseteq X$ and $\theta\in[0,1]$,
the intermediate topological entropies satisfy the bounds
between Bowen and capacity topological entropies:

\begin{equation}\label{eq:entropy-sandwich}
 h^{B}(f,Z)\le\lh_\theta(f,Z)
\le\uh_\theta(f,Z)\le\uch(f,Z),\quad
\lh_\theta(f,Z)\le\lch(f,Z).
\end{equation}

\begin{proposition}[{\cite[Proposition~3.1]{Ju2026}}]\label{prop:closure}
For every $Z\subseteq X$ and $0<\theta\le1$,
\[
\lh_\theta(f,Z)=\lh_\theta(f,\overline Z),
\qquad
\uh_\theta(f,Z)=\uh_\theta(f,\overline Z).
\]
\end{proposition}

\begin{proposition}\label{prop:invariant}
If $f(Z)\subseteq Z$, then for $0<\theta\le1$,
\[
\lh_\theta(f,Z)=\uh_\theta(f,Z)=\lch(f,Z)=\uch(f,Z).
\]
\end{proposition}
\begin{proof}
By continuity, $f(\overline Z)\subseteq\overline{f(Z)}\subseteq\overline Z$.
Since $\overline Z$ is compact and forward invariant, Bowen topological entropy and the lower and upper capacity
topological entropies coincide
\cite[Theorem~11.5]{Pesin1997}:
\[
h^{B}(f,\overline Z)
=\lch(f,\overline Z)=\uch(f,\overline Z).
\]
The conclusion follows from \eqref{eq:entropy-sandwich} and
Proposition~\ref{prop:closure}.
\end{proof}

\section{Intermediate dimensions and entropies}\label{sec:comparison}

Let $(X,d)$ be a compact metric space and $f:X\to X$ a continuous map. We say that $f$ is Lipschitz continuous with Lipschitz constant $L$, if
\(d(fx,fy)\le Ld(x,y)\) for any \(x,y\in X\).
We recall the notion of a locally expanding map
from \cite{BisEtAl2021}. For $\lambda>1$, $f$ is locally
$\lambda$-expanding if there exists $\varepsilon>0$ such that
\[
d(x,y)<\varepsilon
~\Longrightarrow~
d(fx,fy)\geq \lambda d(x,y)
\]
for all distinct $x,y\in X$. In this case, $\lambda$ is called an expanding coefficient
of $f$. Moreover, $f$ is said to be locally expanding
if it is locally $\lambda$-expanding for some $\lambda>1$.

\subsection{Proofs of Theorems~\ref{thm:lipschitz} and~\ref{thm:expansion}}

\begin{proof}[\bfseries Proof of Theorem~\ref{thm:lipschitz}]
The case $\theta=0$ follows from \cite[Theorem~1]{Misiurewicz2004}.
Fix $0<\theta\le1$, $0<\varepsilon<1$ and $s\ge0$.
For any $0<\delta<\varepsilon/L$, set
\[
N=N(\delta)=
\left\lfloor\log_L\frac{\varepsilon}{\delta}\right\rfloor,
\]
where $\lfloor x\rfloor$ denotes the greatest integer less than or equal to $x$.
Let $\{U_i\}$ be any finite or countable cover of
$Z$ with $|U_i|\le\delta$. We may assume that
$U_i \cap Z\ne\varnothing$ for every $i$.
Choose $x_i\in U_i \cap Z$ and put
\[
r_i=\max\left\{|U_i|,\delta^{1/\theta}\right\}.
\]
Thus $\delta^{1/\theta}\le r_i\le\delta$.
Define
\[
n_i=\min\left\{
\left\lfloor\frac{N}{\theta}\right\rfloor,
\left\lfloor\log_L\frac{\varepsilon}{r_i}
\right\rfloor
\right\}.
\]
Since $r_i\le\delta$, we have
\[
\left\lfloor\log_L\frac{\varepsilon}{r_i}
\right\rfloor
\ge
\left\lfloor\log_L\frac{\varepsilon}{\delta}
\right\rfloor=N.
\]
Consequently,
\(
N\le n_i\le N/\theta.
\)
For every $y\in U_i$ and $0\le j<n_i$,
the Lipschitz condition gives
\[
d\left(f^jx_i,f^jy\right)
\le L^jd(x_i,y)
\le L^j|U_i|
\le L^{n_i-1}r_i
<\varepsilon.
\]
Hence
\(
U_i\subseteq B_{n_i}(x_i,\varepsilon),
\)
so $\{B_{n_i}(x_i,\varepsilon)\}$ is a cover of $Z$ with \(
N\le n_i\le N/\theta.
\)
By the definition of $n_i$ and the inequality
$\lfloor t\rfloor\ge t-1$, we obtain
\[
L^{-n_i}
\le L\max\left\{
L^{-N/\theta},\frac{r_i}{\varepsilon}
\right\}.
\]
Since
\(
N>\log_L\frac{\varepsilon}{\delta}-1,
\)
it follows that
\[
L^{-N/\theta}
<\left(\frac{L\delta}{\varepsilon}
\right)^{1/\theta}
\le\left(\frac{L}{\varepsilon}
\right)^{1/\theta}r_i.
\]
Moreover, since $L>1$, $0<\varepsilon<1$,
and $0<\theta\le1$,
\[
\frac{r_i}{\varepsilon}
\le\left(\frac{L}{\varepsilon}
\right)^{1/\theta}r_i.
\]
Therefore,
\[
L^{-n_i}\le
L\left(\frac{L}{\varepsilon}\right)^{1/\theta}r_i.
\]
In particular,
\[
e^{-s(\log L)n_i}
\le C^s\max\left\{|U_i|,\delta^{1/\theta}\right\}^s,
\]
where
\(
C=L\left(\frac{L}{\varepsilon}\right)^{1/\theta}.
\)
Taking the infimum over all such covers
$\{U_i\}$ yields
\[
M_\theta(Z,s\log L,\varepsilon,N(\delta))
\le C^s S_{\theta,\delta}^s(Z).
\]
Since $N(\delta)\to\infty$ as $\delta\to0$ and
$N(\varepsilon L^{-N})=N$,
the function $N(\delta)$ takes every sufficiently large integer value. Hence,
\[
\liminf_{N\to\infty}
M_\theta(Z,s\log L,\varepsilon,N)
\le C^s
\liminf_{\delta\to0}S_{\theta,\delta}^s(Z),
\]
\[
\limsup_{N\to\infty}
M_\theta(Z,s\log L,\varepsilon,N)
\le C^s
\limsup_{\delta\to0}S_{\theta,\delta}^s(Z).
\]
By \eqref{eq:lower-S} and \eqref{eq:upper-S} and the
definitions of intermediate entropies,
\[
\underline h_\theta(f,Z,\varepsilon)
\le(\log L)\underline{\dim}_\theta Z,
\qquad
\overline h_\theta(f,Z,\varepsilon)
\le(\log L)\overline{\dim}_\theta Z.
\]
Letting $\varepsilon\to0$ completes
the proof.
\end{proof}

\begin{proof}[\bfseries Proof of Theorem~\ref{thm:expansion}]
The case $\theta=0$ follows from
\cite[Lemma~5.4]{Fang2012}.
Fix $0<\theta\le1$ and $s\ge0$.
Choose $r_0>0$ such that
\[
d(x,y)<r_0
\implies d(fx,fy)\ge\lambda d(x,y).
\]
Fix $0<\varepsilon<r_0$.
For every $y\in B_n(x,\varepsilon)$,
the local expansion condition gives
\[
\lambda^{n-1}d(x,y)
\le d(f^{n-1}x,f^{n-1}y)
<\varepsilon.
\]
Hence
\(
B_n(x,\varepsilon)
\subseteq B(x,\varepsilon\lambda^{-(n-1)})
\)
and consequently,
\begin{equation}\label{eq:expansion-balls}
|B_n(x,\varepsilon)|
\le2\varepsilon\lambda^{-(n-1)}.
\end{equation}
For any sufficiently small $\delta>0$, set
\[
N=N(\delta)=
\left\lfloor
\log_\lambda\frac{2\varepsilon\lambda}{\delta}
\right\rfloor+1.
\]
Then
\[
2\varepsilon\lambda^{-(N-1)}
<\delta
\le
2\varepsilon\lambda^{-(N-2)}.
\]

Let $\{B_{n_i}(x_i,\varepsilon)\}$ be any
finite or countable cover of
$Z$ with
\(
N\le n_i\le N/\theta,
\)
and put $U_i=B_{n_i}(x_i,\varepsilon)$.
By \eqref{eq:expansion-balls},
\[
|U_i|
\le2\varepsilon\lambda^{-(n_i-1)}
\le2\varepsilon\lambda^{-(N-1)}
<\delta.
\]
Thus $\{U_i\}$ is a cover in the definition of
$S_{\theta,\delta}^s(Z)$.
Furthermore, since
\(
\delta\le2\varepsilon\lambda^{-(N-2)},
\)
we have
\[
\delta^{1/\theta}
\le \left(2\varepsilon\lambda^2 \right)^{1/\theta}
\lambda^{-N/\theta}
\le \left(2\varepsilon\lambda^2 \right)^{1/\theta}
\lambda^{-n_i}.
\]
By \eqref{eq:expansion-balls}, the diameter of each $U_i$ satisfies
\(
|U_i|\le 2\varepsilon\lambda^{1-n_i}.
\)
Consequently,
\[
\max\left\{|U_i|,\delta^{1/\theta}\right\}
\le C\lambda^{-n_i},
\]
where
\(
C=\max\left\{
2\varepsilon\lambda,
(2\varepsilon\lambda^2)^{1/\theta}
\right\}.
\)
It follows that
\[
\max\left\{|U_i|,\delta^{1/\theta}\right\}^s
\le C^s e^{-s(\log\lambda)n_i}.
\]
Taking the infimum over all such
Bowen ball covers gives
\[
S_{\theta,\delta}^s(Z)
\le C^s
M_\theta(Z,s\log\lambda,\varepsilon,N(\delta)).
\]
Since $N(\delta)\to\infty$ as $\delta\to0$
and $N(2\varepsilon\lambda^{3/2-N})=N$,
the function $N(\delta)$ takes every sufficiently large integer value. Hence,
\[
\liminf_{\delta\to0}
S_{\theta,\delta}^s(Z)
\le C^s\liminf_{N\to\infty}
M_\theta(Z,s\log\lambda,\varepsilon,N),
\]
\[
\limsup_{\delta\to0}
S_{\theta,\delta}^s(Z)
\le C^s\limsup_{N\to\infty}
M_\theta(Z,s\log\lambda,\varepsilon,N).
\]
By \eqref{eq:lower-S} and \eqref{eq:upper-S} and the
definitions of intermediate entropies,
\[
(\log\lambda)\underline{\dim}_\theta Z
\le\underline h_\theta(f,Z,\varepsilon),
\qquad
(\log\lambda)\overline{\dim}_\theta Z
\le\overline h_\theta(f,Z,\varepsilon).
\]
Letting $\varepsilon\to0$ completes
the proof.
\end{proof}

\begin{corollary}\label{cor:two-sided}
Let $(X,d)$ be a compact metric space and
$f:X\to X$ a continuous map. Suppose that $f$ is Lipschitz continuous with the Lipschitz constant $L>1$ and is locally
$\lambda$-expanding. Then for any $Z\subseteq X$ and $0\le\theta\le1$,
\begin{align*}
(\log\lambda)\ldim_\theta Z
&\le\lh_\theta(f,Z)\le(\log L)\ldim_\theta Z,\\
(\log\lambda)\udim_\theta Z
&\le\uh_\theta(f,Z)\le(\log L)\udim_\theta Z.
\end{align*}
In particular, if $L=\lambda$, then
\[
\lh_\theta(f,Z)
=(\log L)\ldim_\theta Z,
\qquad
\uh_\theta(f,Z)
=(\log L)\udim_\theta Z.
\]
\end{corollary}
\begin{proof}
The result follows immediately from
Theorems~\ref{thm:lipschitz} and~\ref{thm:expansion}.
\end{proof}

\begin{example}\label{ex:full-shift}
Let
\(
\Sigma_m^+=\{0,1,\ldots,m-1\}^{\NN}
\)
be the one-sided symbolic space of $m$ letters, where $m\ge2$, equipped with the standard metric
\[
d(x,y)=2^{-n(x,y)}
\qquad
\bigl(\forall x=(x_1,x_2,\ldots),\;
y=(y_1,y_2,\ldots)\in\Sigma_m^+\bigr),
\]
where
\[
n(x,y)=
\begin{cases}
\infty, & x=y,\\
\min\{\ell\ge0:x_{\ell+1}\ne y_{\ell+1}\}, & x\ne y.
\end{cases}
\]
Let
\(
\sigma:\Sigma_m^+\to\Sigma_m^+
\)
be the one-sided shift given by
\[
(x_1,x_2,x_3,\ldots)\mapsto(x_2,x_3,\ldots).
\]
Then
\(
d(\sigma x,\sigma y)\le 2d(x,y)
\)
and
\(
d(\sigma x,\sigma y)=2d(x,y)
\)
if $d(x,y)<1.$
Hence $\sigma$ is Lipschitz continuous with Lipschitz constant $2$ and is locally $2$-expanding. Therefore, by Corollary~\ref{cor:two-sided}, for every $Z\subseteq\Sigma_m^+$ and every $0\le\theta\le1$,
\[
\lh_\theta(\sigma,Z)
=(\log 2)\ldim_\theta Z,
\qquad
\uh_\theta(\sigma,Z)
=(\log 2)\udim_\theta Z.
\]
\end{example}

\section{Examples}\label{sec:examples}

Let $f(x)=2x\pmod1$ on $\TT=\mathbb R/\mathbb Z$, with the distance
\[
d_{\TT}(\bar x,\bar y)=\min_{k\in\mathbb Z}|x-y-k|.
\]
Since
\(
d_{\TT}(fx,fy)\le2d_{\TT}(x,y),
\)
with equality when $d_{\TT}(x,y)<1/4$, Corollary~\ref{cor:two-sided} gives
\begin{equation}\label{eq:doubling}
\lh_\theta(f,Z)=(\log2)\ldim_\theta Z,\qquad
\uh_\theta(f,Z)=(\log2)\udim_\theta Z
\end{equation}
for any $Z\subseteq\TT$ and $0\le\theta\le1$.

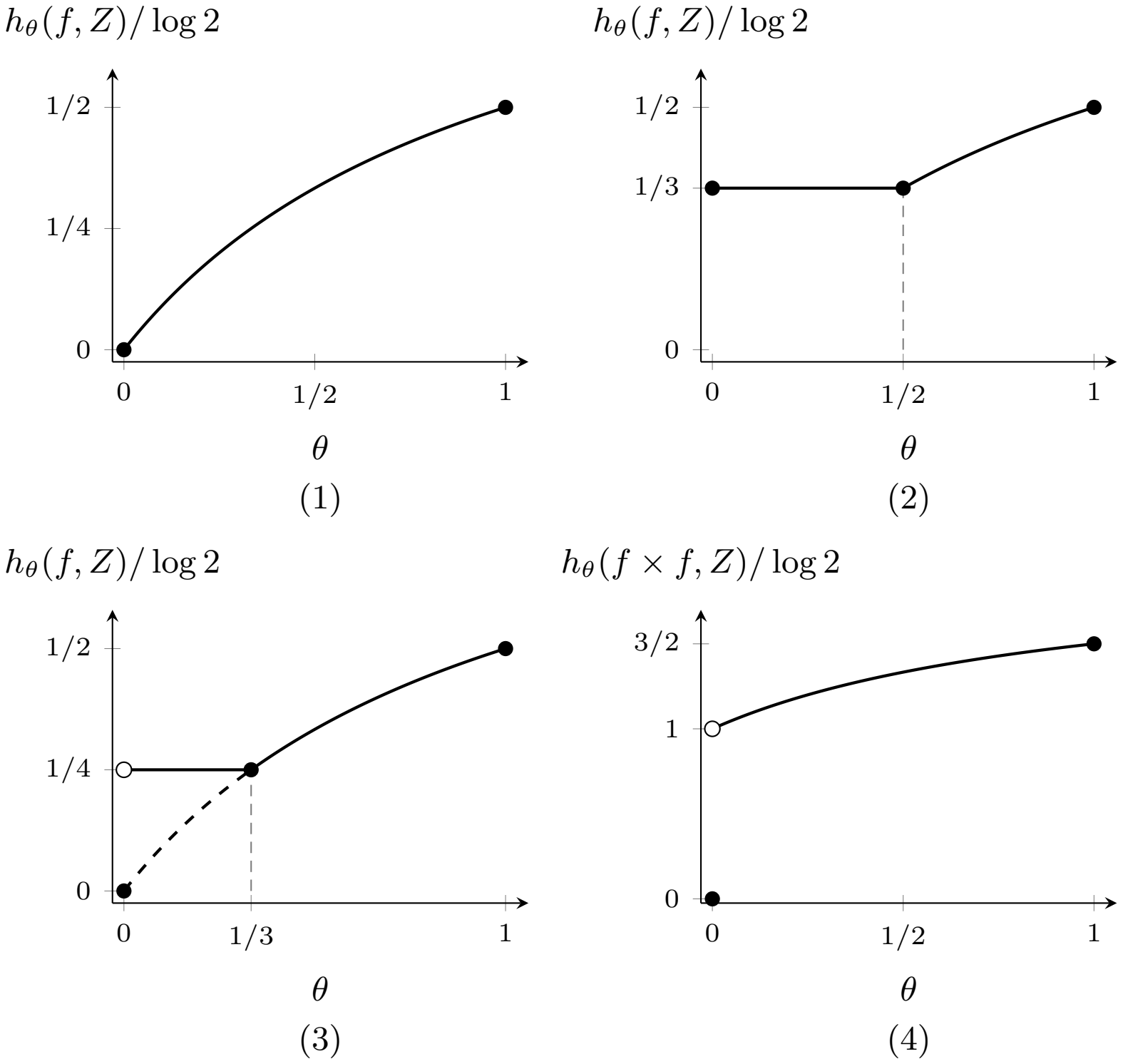
\begin{figure}[H]
\centering
\begin{tikzpicture}
\begin{groupplot}[
group style={group size=2 by 2,horizontal sep=1.6cm,vertical sep=2.3cm},
width=0.43\textwidth,height=0.34\textwidth,
axis lines=left,xmin=-0.03,xmax=1.06,ymin=-0.025,
ylabel={$h_\theta(f,Z)/\log2$},
every axis y label/.style={at={(axis description cs:0,1)},anchor=south,yshift=4pt,font=\small},
xlabel style={align=center},
tick label style={font=\scriptsize},label style={font=\small},
xtick={0,0.5,1},xticklabels={$0$,$1/2$,$1$},
ytick={0,0.25,0.5},yticklabels={$0$,$1/4$,$1/2$},
clip=false]
\nextgroupplot[xlabel={$\theta$\\[2pt](1)},ymax=0.58]
\addplot[black,thick,domain=0:1,samples=100] {x/(1+x)};
\addplot[only marks,mark=*,mark size=1.8pt] coordinates {(0,0) (1,0.5)};
\nextgroupplot[xlabel={$\theta$\\[2pt](2)},ymax=0.58,
ytick={0,0.333333,0.5},yticklabels={$0$,$1/3$,$1/2$}]
\addplot[gray,densely dashed] coordinates {(0.5,0) (0.5,0.333333)};
\addplot[black,thick] coordinates {(0,0.333333) (0.5,0.333333)};
\addplot[black,thick,domain=0.5:1,samples=80] {x/(1+x)};
\addplot[only marks,mark=*,mark size=1.8pt] coordinates {(0,0.333333) (0.5,0.333333) (1,0.5)};
\nextgroupplot[xlabel={$\theta$\\[2pt](3)},ymax=0.58,
xtick={0,0.333333,1},xticklabels={$0$,$1/3$,$1$}]
\addplot[gray,densely dashed] coordinates {(0.333333,0) (0.333333,0.25)};
\addplot[black,thick,dashed,domain=0:0.333333,samples=50] {x/(1+x)};
\addplot[black,thick] coordinates {(0,0.25) (0.333333,0.25)};
\addplot[black,thick,domain=0.333333:1,samples=80] {x/(1+x)};
\addplot[only marks,mark=*,mark size=2pt,mark options={fill=white}] coordinates {(0,0.25)};
\addplot[only marks,mark=*,mark size=1.8pt] coordinates {(0,0) (0.333333,0.25) (1,0.5)};
\nextgroupplot[ylabel={$h_\theta(f\times f,Z)/\log2$},xlabel={$\theta$\\[2pt](4)},ymax=1.7,
ytick={0,1,1.5},yticklabels={$0$,$1$,$3/2$}]
\addplot[black,thick,domain=0:1,samples=100] {1+x/(1+x)};
\addplot[only marks,mark=*,mark size=2pt,mark options={fill=white}] coordinates {(0,1)};
\addplot[only marks,mark=*,mark size=1.8pt] coordinates {(0,0) (1,1.5)};
\end{groupplot}
\end{tikzpicture}
\caption{Intermediate entropy spectra for the four examples ($p=1$ in (1)).}\label{fig:spectra}
\end{figure}

By Proposition~\ref{prop:invariant}, the intermediate entropies
of forward invariant subsets coincide with
the capacity entropies for $0<\theta\le1$.
The following examples are based on those of
Falconer et al.~\cite{FFK2020} and concern subsets that are not forward invariant, which allows for different intermediate entropy spectra as illustrated in Fig.~\ref{fig:spectra}.

We also use the bi-Lipschitz invariance of intermediate
dimensions for subsets of Euclidean spaces, circles and tori \cite{FalconerSurvey2021,Banaji2023}, i.e., if
$g:F\to g(F)$ is bi-Lipschitz, then for every $\theta\in[0,1]$,
\(
\ldim_\theta g(F)=\ldim_\theta F
\)
and
\(
\udim_\theta g(F)=\udim_\theta F.
\)

\begin{example}[Continuous and strictly increasing]\label{ex:polynomial}
Let $p>0$ and 
\[
F_p=\left\{0,\frac{1}{1^p},\frac{1}{2^p},\frac{1}{3^p},\ldots\right\}.
\]
Falconer et al. \cite[Proposition~3.1]{FFK2020} prove
\[
\dim_\theta F_p=\frac{\theta}{p+\theta},\qquad 0\le\theta\le1.
\]
Put
\(
Z=\frac12F_p\subset\TT.
\)
By bi-Lipschitz invariance,
\[
\dim_\theta Z=\dim_\theta F_p=\frac{\theta}{p+\theta},
\qquad 0\le\theta\le1.
\]
Consequently, \eqref{eq:doubling} yields
\[
h_\theta(f,Z)=\frac{\theta}{p+\theta}\log2,
\qquad 0\le\theta\le1.
\]
\end{example}

\begin{example}[Continuous at $0$, part constant, part strictly increasing]
\label{ex:half}
Let $E \subset[0,1]$ be the self-similar Cantor set determined by
\(
E=\tfrac18 E\ \cup\ \bigl(\tfrac78+\tfrac18E\bigr).
\)
Let
\(
F=F_1\cup E
\) and 
\(Z=\frac12(F_1\cup E)\subset\TT.
\)
Falconer et al. \cite[Sec.~3.2, Example~2]{FFK2020} showed that
\[
\dim_\theta F=\max\left\{\frac{\theta}{1+\theta},\frac13\right\}.
\]
By  bi-Lipschitz invariance and \eqref{eq:doubling},
\[
h_\theta(f,Z)=
\begin{cases}
\dfrac13\log2,&0\le\theta\le\dfrac12,\\[2mm]
\dfrac{\theta}{1+\theta}\log2,&\dfrac12\le\theta\le1.
\end{cases}
\]
\end{example}

\begin{example}[Discontinuous at $0$, part constant, part strictly increasing]
\label{ex:third}
Following \cite[Sec.~3.2, Example~3]{FFK2020}, let $F=E\cup F_1$, where
$E\subset\mathbb R$ is any bounded closed countable set with
\(
\underline{\dim}_{\mathrm B}E=\dim_{\mathrm A}E=\frac14.
\)
Here $\dim_{\mathrm A}$ denotes the Assouad dimension.
Then
\[
\dim_{\mathrm H}F=0,
\qquad
\dim_\theta F
=\max\left\{\frac{\theta}{1+\theta},\frac14\right\},
\quad 0<\theta\le1.
\]
By translating and rescaling we may assume without loss of generality that
$F\subset[0,1]$. Put
\(
Z=\frac{1}{2}F\subset\TT.
\)
By bi-Lipschitz invariance and
\eqref{eq:doubling},
\[
h_\theta(f,Z)=
\begin{cases}
0,&\theta=0,\\[1mm]
\dfrac14\log2,&0<\theta\le\dfrac13,\\[2mm]
\dfrac{\theta}{1+\theta}\log2,&\dfrac13\le\theta\le1.
\end{cases}
\]
\end{example}

\begin{remark}\label{rem:distinction}
Let $Z_1$ be the set in Example~\ref{ex:polynomial} with $p=1$, and
let $Z_2$ be the set in Example~\ref{ex:third}. Then
\[
h^{B}(f,Z_1)=h^{B}(f,Z_2)=0,
\]
and
\[
\lch(f,Z_1)=\uch(f,Z_1)
=\lch(f,Z_2)=\uch(f,Z_2)=\frac12\log 2.
\]
However, for every $0<\theta<1/3$,
\[
h_\theta(f,Z_1)=
\frac{\theta}{1+\theta}\log 2
<\frac14\log 2
=h_\theta(f,Z_2).
\]
Thus intermediate topological entropies can distinguish
subsets with the same Bowen and capacity topological entropies.
As shown in Fig.~\hyperref[fig:spectra]{\ref*{fig:spectra}(3)}, the black dashed
and solid curves represent the intermediate entropy spectra
of $Z_1$ and $Z_2$, respectively, which differ for $0<\theta<1/3$.
\end{remark}

\begin{example}[Discontinuous at $0$, strictly increasing]
\label{ex:product}
Equip $\TT^2$ with
\[
d_\infty((x_1,x_2),(y_1,y_2))
=\max\{d_{\TT}(x_1,y_1),d_{\TT}(x_2,y_2)\},
\]
and let
\[
(f\times f)(x,y)=(2x,2y)\pmod1.
\]
Let
\[
F_{\log}=\{0, 1/\log 2, 1/\log 3, 1/\log 4, \ldots\},
\qquad
F=F_1\times F_{\log} \subset \RR^{2}.
\]
By \cite[Sec.~3.2, Example~4]{FFK2020},
$\dim_{\mathrm H}F=0$ and
\[
\qquad
\dim_\theta F
=\frac{\theta}{1+\theta}+1,
\quad 0<\theta\le1.
\]
Put
\(
Z=\frac{1}{4}F\subset\TT^2.
\)
By bi-Lipschitz invariance,
\[
\dim_\theta Z=\dim_\theta F,
\qquad 0\le\theta\le1.
\]
Moreover,
\[
d_\infty((f\times f)x,(f\times f)y)
\le 
2d_\infty(x,y)
\]
with equality when $d_\infty(x,y)<1/4$. Hence, by Corollary~\ref{cor:two-sided},
\[
h_\theta(f\times f,Z)=
\begin{cases}
0,&\theta=0,\\[1mm]
\left(\dfrac{\theta}{1+\theta}+1\right)\log2,
&0<\theta\le1.
\end{cases}
\]
\end{example}

\section{Continuity inequalities for intermediate topological entropies}\label{sec:continuity}

Falconer \cite[Proposition~14.2]{FalconerSurvey2021}
gave the following continuity inequalities for intermediate
dimensions. For every nonempty bounded set $Z\subseteq\RR^d$ and $0<\theta<\phi\le1$,
\begin{align}
\udim_\theta Z
&\le \udim_\phi Z
\le \frac{\phi}{\theta}\udim_\theta Z,
\label{eq:dimension-continuity-first}\\
\udim_\theta Z
&\le \udim_\phi Z \le \frac{\theta}{\phi}\udim_\theta Z
+\left(1-\frac{\theta}{\phi}\right)d,
\label{eq:dimension-continuity-second}
\end{align}
with the same inequalities  holding for the lower intermediate dimensions. The second inequality was first established by Falconer et al. \cite[Proposition~2.1]{FFK2020}.

For intermediate topological entropies, an analogue of
\eqref{eq:dimension-continuity-first} was established
for nonautonomous dynamical systems in
\cite[Proposition~2.8]{Ju2026}.
In particular, if $(X,d)$ is a compact metric space
and $f:X\to X$ is a continuous self-map, then for every $Z\subseteq X$, we have
\begin{equation}\label{eq:upper-entropy-monotonicity}
\uh_\theta(f,Z)
\le \uh_\phi(f,Z)
\le \frac{\phi}{\theta}\uh_\theta(f,Z),
\end{equation}
with the same inequalities holding for the lower intermediate entropies. This naturally raises the question of
whether \eqref{eq:dimension-continuity-second}
admits a dynamical counterpart of intermediate entropies.

The doubling maps considered in Sec.~\ref{sec:examples} provide
a natural motivation for such an inequality.
For the doubling map $T_d$ on the $d$-dimensional
torus $\mathbb T^d$, Corollary~\ref{cor:two-sided} gives
\(
\overline h_\theta(T_d,Z)
=(\log 2)\overline{\dim}_\theta Z.
\)
Thus, by \eqref{eq:dimension-continuity-second} and
$h_{\mathrm{top}}(T_d)=d\log 2$, we obtain
\[
\overline h_\phi(T_d,Z)
\le \frac{\theta}{\phi}\overline h_\theta(T_d,Z)
+\left(1-\frac{\theta}{\phi}\right)h_{\mathrm{top}}(T_d).
\]
This motivates us to extend the inequality to arbitrary continuous self-maps of compact metric spaces.

\begin{proof}[\bfseries Proof of Theorem~\ref{thm:entropy-continuity}]
The proof is inspired by the argument of
Falconer et al. \cite[Proposition~2.1]{FFK2020}.
We only prove \eqref{eq:lower-entropy-continuity}
since \eqref{eq:upper-entropy-continuity} is similar.
The cases
$\lh_\theta(f,Z)=h_{\mathrm{top}}(f)$ and
$h_{\mathrm{top}}(f)=+\infty$ are trivial.
Thus we assume that
\(
0 \le \lh_\theta(f,Z)<h_{\mathrm{top}}(f)<\infty.
\)
Suppose that
\(
\lh_\theta(f,Z)<s<h_{\mathrm{top}}(f)<a
\) and $s<t\le a$.
For every $\varepsilon>0$, there exists $C\ge1$
such that
\(
r_n(X,\varepsilon)\le Ce^{an}
\)
for all $n \in \NN.$

For sufficiently large $N\in\NN$, consider any
finite or countable cover
$\{B_{n_i}(x_i,\varepsilon)\}_{i\in I}$ of $Z$
satisfying
\(
N\le n_i\le N/\theta
\)
for all $i\in I$.
Let
\[
I_0=\left\{i\in I:
N\le n_i<\frac{\phi N}{\theta}\right\},
\qquad
I_1=\left\{i\in I:
\frac{\phi N}{\theta}\le n_i\le\frac N\theta
\right\}.
\]
Set $m=\lceil\phi N/\theta\rceil$, where
$\lceil x\rceil$ denotes the smallest integer
greater than or equal to $x$.
For each \(i\in I_0\), let $\{y_{i,j}:j\in J_i\}$ be an
$(m-n_i,\varepsilon)$-spanning set for $X$
of minimum cardinality. Then
\[
X=\bigcup_{j\in J_i}
B_{m-n_i}(y_{i,j},\varepsilon)
\quad\text{and}\quad
\operatorname{card}J_i
=r_{m-n_i}(X,\varepsilon)
\le Ce^{a(m-n_i)}.
\]
Put
\[
E_{i,j}
=B_{n_i}(x_i,\varepsilon)
\cap f^{-n_i}
\bigl(B_{m-n_i}(y_{i,j},\varepsilon)\bigr).
\]
For each nonempty $E_{i,j}$, choose
$z_{i,j}\in E_{i,j}$, it is easy to prove that 
\(
E_{i,j}\subseteq B_m(z_{i,j},2\varepsilon).
\)
Thus for each $i\in I_0$, $B_{n_i}(x_i,\varepsilon)$ can be covered by at most
$Ce^{a(m-n_i)}$ Bowen balls of length $m$
and radius $2\varepsilon$.

Then
\(
\{B_m(z_{i,j},2\varepsilon)\}_{i\in I_0,j\in J_i}
\cup
\{B_{n_i}(x_i,2\varepsilon)\}_{i\in I_1}
\)
is a cover of $Z$ with all Bowen ball lengths
between $m$ and $m/\phi$.
Taking sums with respect to this cover:
\begin{align*}
&\quad \sum_{i\in I_0}\sum_{j\in J_i}e^{-tm}
+\sum_{i\in I_1}e^{-tn_i}\\
&\le
C\sum_{i\in I_0}e^{a(m-n_i)-tm}
+\sum_{i\in I_1}e^{-sn_i}\\
&=
C\sum_{i\in I_0}
e^{-sn_i+(a-t)m-(a-s)n_i}
+\sum_{i\in I_1}e^{-sn_i}\\
&\le
Ce^{a-t}\sum_{i\in I_0}
e^{-sn_i+[(a-t)\phi/\theta-(a-s)]N}+\sum_{i\in I_1}e^{-sn_i}
\quad\text{(since $m<\phi N/\theta+1$)}\\
&\le
Ce^{a-t}\sum_{i\in I}e^{-sn_i},
\end{align*}
provided that
\[
t\ge
\frac{\theta}{\phi}s+
\left(1-\frac{\theta}{\phi}\right)a,
\]
which implies that
\[
M_\phi(Z,t,2\varepsilon,m)
\le Ce^{a-t}M_\theta(Z,s,\varepsilon,N).
\]

Since $s>\lh_\theta(f,Z)$ and
$m=\lceil\phi N/\theta\rceil\to\infty$
as $N\to\infty$, 
\[
\underline m_\phi(Z,t,2\varepsilon)
\le Ce^{a-t}\underline m_\theta(Z,s,\varepsilon)
=0.
\]
Hence $\lh_\phi(f,Z,2\varepsilon)\le t$.
Letting $\varepsilon\to0$, then
$t\downarrow\frac{\theta}{\phi}s+
(1-\frac{\theta}{\phi})a$,
$s\downarrow\lh_\theta(f,Z)$ and
$a\downarrow h_{\mathrm{top}}(f)$,
we obtain \eqref{eq:lower-entropy-continuity}.
\end{proof}

Suppose that $h_{\mathrm{top}}(f)<\infty$.
Note that the right hand inequality of
\eqref{eq:upper-entropy-monotonicity}
gives a stronger lower bound for $\uh_\theta(f,Z)$ than that obtained from
\eqref{eq:upper-entropy-continuity} precisely when
\(
\frac{\theta}{\phi}
\le \frac{h_{\mathrm{top}}(f)}{\uh_\phi(f,Z)}-1,
\)
which is the case for all $0<\theta<\phi\le1$ if $\uh_\phi(f,Z)\le\frac12 h_{\mathrm{top}}(f)$; similarly for lower intermediate entropies.

\begin{corollary}
Let $(X,d)$ be a compact metric space and $f: X \to X$ a continuous map.
If $h_{\mathrm{top}}(f)<\infty$, then for any $Z\subseteq X$ and $0<\theta\le1$,
\begin{equation}\label{eq:upper-entropy-lower-bound-1}
\uh_\theta(f,Z)
\ge h_{\mathrm{top}}(f)
-\frac{h_{\mathrm{top}}(f)-\uch(f,Z)}{\theta}
\end{equation}
and
\begin{equation}\label{eq:upper-entropy-lower-bound-2}
\uh_\theta(f,Z)\ge\theta\uch(f,Z),
\end{equation}
with corresponding inequalities where
$\uh_\theta$ and $\uch$ are replaced by
$\lh_\theta$ and $\lch$.
\end{corollary}

Again, \eqref{eq:upper-entropy-lower-bound-2}
gives a better lower bound than
\eqref{eq:upper-entropy-lower-bound-1}
if and only if
\(
\theta\le
\frac{h_{\mathrm{top}}(f)}{\uch(f,Z)}-1,
\)
which is the case for all $\theta\in(0,1]$
if $\uch(f,Z)\le\frac12 h_{\mathrm{top}}(f)$,
and similarly for lower intermediate entropies.

\section*{Acknowledgments}
The first author thanks Professor Bilel Selmi for his careful reading of the manuscript and valuable comments and suggestions, and Professor Zhiming Li for his kind invitation to give a talk on this work.

\section*{Statements and Declarations}
\noindent\textbf{Data Availability.}
No data was used for the research described in the article.

\noindent\textbf{Competing interests.}
The authors declare no competing interests.

\end{document}